\documentclass[11pt]{amsart}

\usepackage[T1]{fontenc}
\usepackage[utf8]{inputenc}
\usepackage{lmodern}
\usepackage{amsmath, amssymb, amsthm, mathtools}
\usepackage{enumitem}
\usepackage{microtype}
\usepackage{xcolor}
\usepackage[margin=1.15in]{geometry}
\usepackage{hyperref}

\hypersetup{
    colorlinks = true,
    linkcolor = blue!55!black,
    citecolor = blue!55!black,
    urlcolor = blue!55!black
}

\numberwithin{equation}{section}

\newtheorem{theorem}{Theorem}[section]
\newtheorem{proposition}[theorem]{Proposition}
\newtheorem{lemma}[theorem]{Lemma}
\newtheorem{corollary}[theorem]{Corollary}
\newtheorem*{theorem*}{Theorem}
\theoremstyle{definition}
\newtheorem{definition}[theorem]{Definition}

\newcommand{\Z}{\mathbb Z}
\newcommand{\Q}{\mathbb Q}

\newcommand{\Fp}{\mathbb{F}_p}

\title{A Criterion for Complete Alexander Neighbors}
\author{Mingyu Oh}

\address{Department of Mathematics, Chung-Ang University, Seoul, Republic of Korea}

\date{\today}



\begin{document}

\begin{abstract}
    A knot is called a complete Alexander neighbor if, for every Alexander polynomial, there is a knot obtained by one crossing change having that Alexander polynomial. We characterize complete Alexander neighbors by cyclicity of the Alexander module and a norm congruence. We determine when a connected sum has this property and construct examples with arbitrarily many prime summands.
\end{abstract}

\maketitle

\section{Introduction}
For knots $K$ and $J$ in $S^3$, let $d_G(K,J)$ be their Gordian distance, the minimum number of crossing changes required to transform one into the other. We normalize the Alexander polynomial by $\Delta_K(t)=\Delta_K(t^{-1})$ and $\Delta_K(1)=1$. Throughout, an Alexander polynomial means a symmetric Laurent polynomial in $\Z[t,t^{-1}]$ taking the value one at $t=1$. Every such polynomial is realized by a knot of unknotting number one, by Kondo \cite{Kondo} and Sakai \cite{Sakai}.

\begin{definition}
A knot $K$ is a \emph{complete Alexander neighbor} if, for every Alexander polynomial $B$, there is a knot $J$ with $d_G(K,J)=1$ and $\Delta_J=B$.
\end{definition}

Nakanishi and Okada \cite[p.~1017]{NO} asked whether such a knot can have nontrivial Alexander polynomial. Wright \cite[Question 1.2]{Wright} studied the question and obtained several obstructions. Kawauchi \cite[Corollary 5.2]{Kawauchi} had shown that any two distinct Alexander polynomials, one of slice type, can be realized by a pair of knots at Gordian distance one. The complete Alexander neighbor problem requires the first knot to remain fixed as the second polynomial varies.

In recent work, GPT-6.3-Astra and Y. Liu \cite[Proposition 2 and Theorems 1, 5]{Liu} constructed complete Alexander neighbors of unknotting number one, determined their possible Alexander polynomial breadths, and proved that a complete Alexander neighbor has determinant one and no self-reciprocal irreducible factor in its Alexander polynomial over $\Q$ or any finite prime field. Their construction uses a factorization $D=F\overline{F}$ with comaximal factors, where $\overline{F}(t)=F(t^{-1})$. They ask whether the condition on irreducible factors suffices for knots of unknotting number one.

We answer this last question: no knot with Alexander polynomial $145-72(t^2+t^{-2})$ is a complete Alexander neighbor, even though this polynomial has the required factorization properties in every characteristic. In contrast, the polynomial $13-6(t^2+t^{-2})$ is realized by complete Alexander neighbors, although it has no factorization into comaximal reciprocal factors.

We also show that the property of being a complete Alexander neighbor is inherited by connected summands and give a criterion for a connected sum to have this property. In particular, a prime summand with nontrivial Alexander polynomial cannot be repeated. Nevertheless, there are fibered complete Alexander neighbors with arbitrarily many prime summands, each having nontrivial Alexander polynomial.

\section{A criterion for complete Alexander neighbors}
Let $\Lambda=\Z[t,t^{-1}]$ and $\overline{f}(t)=f(t^{-1})$. We write $v^*=\overline{v}^T$ for a column vector $v$. Let $m(K)$ denote the Nakanishi index, the minimum size of a square presentation matrix for the Alexander module of $K$ \cite{Nakanishi}. In particular, $m(K)=0$ when that module is zero. We say that a Laurent polynomial $f$ is self-reciprocal if $f$ and $\overline{f}$ are the same up to the multiplication by a unit. Two elements of $\Lambda$ are comaximal if they generate the unit ideal $(1)$.

\begin{lemma}\label{lem:symmetric}
Let $D$ be an Alexander polynomial. Every element of $\Lambda/(D)$ fixed by the involution $f\mapsto\overline{f}$ has a symmetric representative, and every symmetric class has a representative taking the value 1 at $t=1$.
\end{lemma}
\begin{proof}
If $f-\overline{f}=Dq$, then taking the involution gives $\overline{f}-f=\overline{D}\overline{q}=D\overline{q}$, and so $\overline{q}=-q$. Thus $q=g-\overline{g}$ for some $g\in\Lambda$, obtained by taking the positive-degree terms of $q$. The polynomial $f-Dg$ is symmetric because $f-\overline{f}=D(g-\overline{g})$. Hence $f-Dg$ is a desired symmetric representative. For a symmetric representative $B$, the polynomial $B+(1-B(1))D$ has the same residue as $B$ and takes the value 1 at $t=1$.
\end{proof}

We use the surgery description of an Alexander matrix \cite{Rolfsen,NO}. Choose a Hermitian Alexander matrix $M$ (that is, $M^*=M$) of $K$ arising from this description, with $M(1)$ diagonal and diagonal entries $\pm1$. If $D=\Delta_K$, then $\det M=\pm D$. By Nakanishi and Okada \cite[Proposition 6]{NO}, the Alexander polynomials obtainable from the fixed knot $K$ by a single crossing change are the normalized determinants of matrices
\begin{equation}\label{eq:border}
\begin{pmatrix} M&v\\ v^*&c\end{pmatrix},\qquad v(1)=0,\quad c=\overline{c} ,\quad c(1)=\pm1.
\end{equation}

\begin{lemma}\label{lem:cyclic}
Suppose that the Alexander module of $K$ is cyclic and that $D=\Delta_K\ne1$. Then it is isomorphic to $\Lambda/(D)$, and there is a symmetric $h\in\Lambda$, invertible modulo $D$, such that an Alexander polynomial $B\ne D$ is realized at Gordian distance one from $K$ if and only if
\begin{equation}\label{eq:weighted}
h r\overline{r}\equiv\pm B\pmod D
\end{equation}
for some $r\in\Lambda$.
\end{lemma}
\begin{proof}
Choose a vector $w$ representing a generator of the Alexander module of $K$. Put $C=\operatorname{adj}(M)$, the adjugate matrix of $M$. Since the columns of $(M \quad w)$ generate the free module, this matrix has a right inverse. The Cauchy--Binet formula shows that its maximal minors generate the ideal (1). These minors are, up to sign, $\det M$ and the entries of $Cw$.

Since $CM=(\det M)I$, the polynomial $D$ annihilates the Alexander module. Moreover, if $rw$ is in the image of $M$, all entries of $rCw$ are divisible by $D$. The preceding unit ideal identity implies $D\mid r$. Hence the Alexander module is $\Lambda/(D)$.

Let $h=w^*Cw$. The adjugate is Hermitian, so $h=\overline{h}$. Every standard basis vector $e_i$ can be written as $e_i=a_iw+Mz_i$ for some $a_i\in\Lambda$ and vector $z_i$. Consequently,
\[
(Cw)_i=e_i^*Cw\equiv\overline{a_i} h\pmod D.
\]
Since $D$ and the entries of $Cw$ generate the unit ideal, so do $D$ and $h$. In particular, $h$ is invertible modulo $D$.

For any vector $v$, write $v=rw+Mz$ for some $r\in\Lambda$ and vector $z$. It follows that
\[
v^*Cv\equiv hr\overline{r}\pmod D.
\]
The determinant in \eqref{eq:border} is $c\det M-v^*Cv$. This proves necessity of \eqref{eq:weighted}.

Conversely, given $r$ satisfying \eqref{eq:weighted}, choose $\varepsilon\in\{1,-1\}$ with $hr\overline{r}\equiv-\varepsilon B\pmod D$. Take $v$ representing the class of $rw$. Since $M(1)$ is unimodular, adding $Mz$ for a suitable constant integral vector $z$ arranges $v(1)=0$. Then
\[
c=\frac{\varepsilon B+v^*Cv}{\det M}
\]
belongs to $\Lambda$, is symmetric, and satisfies $c(1)=\pm1$. The determinant in \eqref{eq:border} is $\varepsilon B$. The resulting knot is distinct from $K$ because $B\ne D$, which proves sufficiency.
\end{proof}

\begin{theorem}\label{thm:criterion}
A knot $K$ is a complete Alexander neighbor if and only if $m(K)\le1$ and, for every symmetric $B\in\Lambda$, the congruence
\begin{equation}\label{eq:norm}
r\overline{r}\equiv\pm B\pmod{\Delta_K}
\end{equation}
has a solution $r\in\Lambda$.
\end{theorem}
\begin{proof}
If $\Delta_K=1$, its Alexander module is zero. For any target polynomial $B$, choose a knot $J$ with $u(J)=1$ and $\Delta_J=B$ by \cite{Kondo,Sakai}. Then $K\#J$ has polynomial $B$ and is at distance one from $K$, since $J$ is nontrivial and prime decomposition is unique \cite{Schubert}. Both conditions of the theorem hold.

Assume $D=\Delta_K\ne1$. If $K$ is a complete Alexander neighbor, it has a neighbor with Alexander polynomial one. The corresponding matrix \eqref{eq:border} is invertible over $\Lambda$. Its first rows show that the columns of $[M\ v]$ generate the free module, so the Alexander module of $K$ is cyclic. Lemma \ref{lem:cyclic} gives $m(K)=1$.

For a cyclic Alexander module, Lemma \ref{lem:cyclic} gives the exact condition \eqref{eq:weighted} for targets $B\ne D$. The residue zero is attained by $r=0$, and Lemma \ref{lem:symmetric} shows that all fixed residues are represented by normalized Alexander polynomials. Since multiplication by the symmetric unit $h$ permutes these residues, solvability of \eqref{eq:weighted} for all targets is equivalent to solvability of \eqref{eq:norm} for all symmetric $B$.

For the target $D$ itself, a connected sum with a nontrivial unknotting-number-one knot having Alexander polynomial one supplies a distinct neighbor. This completes both implications.
\end{proof}

Thus, among knots with cyclic Alexander module, completeness depends only on the Alexander polynomial. For knots of unknotting number one, the criterion $r\overline{r}\equiv\pm B$ already follows from the surgery description with a one-by-one matrix; see \cite{Kawauchi,Nakanishi2012,NO,Wright}. The coefficient $h$ in Lemma \ref{lem:cyclic} is needed for a general cyclic Alexander module and disappears when all targets are considered.

\section{Factorizations and congruences}
\begin{proposition}\label{prop:crt}
Suppose that an Alexander polynomial $D$ satisfies $D=F\overline{F}$ for some $F\in\Lambda$ such that $F$ and $\overline{F}$ are comaximal. Then every knot with Alexander polynomial $D$ and cyclic Alexander module is a complete Alexander neighbor.
\end{proposition}
\begin{proof}
For any symmetric $B$, the Chinese remainder theorem gives $r$ with
\[
r\equiv B\pmod F,\qquad r\equiv1\pmod{\overline{F}}.
\]
Taking reciprocals shows that $r\overline{r}\equiv B$ modulo both $F$ and $\overline{F}$. Comaximality implies $r\overline{r}\equiv B\pmod D$, so Theorem \ref{thm:criterion} applies.
\end{proof}

For knots of unknotting number one, Proposition \ref{prop:crt} is \cite[Proposition 2]{Liu}. For example, taking $F=1+2(t-t^{-1})$ gives
\[
F-(t-t^{-1})(F+\overline{F})=1,\qquad F\overline{F}=9-4(t^2+t^{-2}).
\]
Thus this polynomial is realized by a complete Alexander neighbor of unknotting number one.

\begin{theorem}\label{thm:det}
If $K$ is a complete Alexander neighbor, then $\det(K)=1$ and $\Delta_K(z)>0$ for every complex number $z$ on the unit circle.
\end{theorem}
\begin{proof}
Put $D=\Delta_K$ and $d=|D(-1)|$. By Theorem \ref{thm:criterion}, every integer is a square or the negative of a square modulo $d$. If $p^2\mid d$ for a prime $p$, the residue $p$ contradicts this condition. If a prime $p\equiv1\pmod4$ divides $d$, any quadratic nonresidue modulo $p$ contradicts it. If two distinct primes $p,q\equiv3\pmod4$ divide $d$, choose an integer congruent to $1$ modulo $p$ and $-1$ modulo $q$; neither sign is a square modulo both. Since $d$ is odd, the only remaining possibilities are $d=1$ and $d=p$ for a prime $p\equiv3\pmod4$.

In the latter case, $D(-1)=-p$, because symmetry gives $D(-1)\equiv D(1)=1\pmod4$. The real-valued continuous function $D(e^{i\theta})$ therefore vanishes at some point $z$ on the unit circle. Applying \eqref{eq:norm} to the constant $p-1$ and evaluating at $z$ gives $|r(z)|^2=\pm(p-1)$, so the sign must be positive. Evaluating at $-1$ then gives $r(-1)^2\equiv-1\pmod p$, a contradiction. Thus $d=1$ and $D(-1)=1$.

Write $D(t)=f(t+t^{-1})$ for $f\in\Z[x]$. Such an expression exists by the recurrence for $t^j+t^{-j}$. We have $f(2)=f(-2)=1$. If $f$ has two distinct roots in $(-2,2)$, an integral linear polynomial takes opposite nonzero signs at the two roots. Neither sign of that polynomial can be represented by $r\overline{r}$ modulo $D$, since $r\overline{r}$ is nonnegative on the unit circle. This contradicts \eqref{eq:norm}.

If $f$ has exactly one root $\alpha\in(-2,2)$, its multiplicity is even. Let $g\in\Z[x]$ be a minimal polynomial of $\alpha$ over $\Q$, with denominators cleared. Then $g'(\alpha)\ne0$. By \eqref{eq:norm}, the nonnegative function $r(e^{i\theta})\overline{r(e^{i\theta})}$, expressed as a polynomial in $x=2\cos\theta$, is of the form $\pm g(x)+f(x)q(x)$ for $q\in\Z[x]$. It has a simple zero at $\alpha$ and hence changes sign, a contradiction. Thus $f$ has no root in $[-2,2]$ and is positive there.
\end{proof}

The determinant assertion also follows from \cite[Theorem 5]{Liu}. We record a congruence proof of the finite-field assertion of that theorem.

\begin{proposition}\label{prop:finite}
If $K$ is a complete Alexander neighbor, then for every prime $p$ the reduction of $\Delta_K$ in $\Fp[t,t^{-1}]$ has no self-reciprocal irreducible factor.
\end{proposition}
\begin{proof}
Suppose that such a factor has a root $a$ in a finite extension of $\Fp$. By Theorem \ref{thm:det}, $a\ne\pm1$. The map $a\mapsto a^{-1}$ gives a nontrivial automorphism of $\Fp(a)$ fixing $b=a+a^{-1}$. Hence $T^2-bT+1$ is irreducible over $\Fp(b)$.

Write $\Delta_K(t)=f(x)$ with $x=t+t^{-1}$. Let $g\in\Z[x]$ be a monic lift of the minimal polynomial of $b$ over $\Fp$, and put $I=(p,g)$ in $\Z[x]$. Then $f\in I$. Every Laurent polynomial can be expressed as $A(x)+tB(x)$ with $A,B\in\Z[x]$, and its norm is $A^2+xAB+B^2$.
If this norm belongs to $I$, reduction in the field $\Fp(b)[T]/(T^2-bT+1)$ shows that $A,B\in I$. The norm therefore belongs to $I^2$.

We claim that either $p$ or $g$ is not in $I^2+(f)$. If the reduction of $f$ is divisible by $g^2$ modulo $p$, then $g\notin I^2+(f)$ by reduction modulo $p$. Otherwise, if $p\in I^2+(f)$, write $p=H+fq$ with $H\in I^2$. Reduction modulo $p$ implies $g\mid q$ modulo $p$, so $q\in I$ and hence $p\in I^2$. This is impossible: modulo the monic polynomial $g$, the quotient $\Z[x]/(g)$ is free over $\Z$, and $p$ does not belong to the ideal generated by $p^2$ there.

Choose $L$ equal to $p$ or $g$ with $L\in I\setminus(I^2+(f))$. Theorem \ref{thm:criterion} would represent $\pm L$ as a norm modulo $f$. The norm would then belong to $I$ and hence to $I^2$, forcing $L\in I^2+(f)$. This is a contradiction.
\end{proof}

\begin{theorem}\label{thm:sum}
Let $K=K_1\#\cdots\# K_n$. Then $K$ is a complete Alexander neighbor if and only if the following conditions hold:
\begin{enumerate}
\item Each $K_i$ is a complete Alexander neighbor.
\item $\Delta_{K_i}$ and $\Delta_{K_j}$ are comaximal in $\Lambda$ whenever $i\ne j$.
\item There is at most one $i$ for which $r\overline{r}\equiv-1\pmod{\Delta_{K_i}}$ has no solution in $\Lambda$.
\end{enumerate}
\end{theorem}
\begin{proof}
Write $D_i=\Delta_{K_i}$ and $D=\prod_i D_i=\Delta_K$. Recall that the Alexander module of a connected sum is the direct sum of those of its summands \cite{Lickorish}.

If $K$ is a complete Alexander neighbor, its Alexander module is cyclic, so each summand has cyclic Alexander module. Since $D_i\mid D$, the norm congruences of Theorem \ref{thm:criterion} remain soluble modulo each $D_i$. This proves (1).

If $D_i,D_j$ belong to a common maximal ideal of $\Lambda$, reducing $\bigoplus_k\Lambda/(D_k)$ modulo that ideal gives a vector space of dimension at least two over the residue field. This contradicts cyclicity and proves (2).

If the congruence for $-1$ has no solution for two indices $i,j$, the Chinese remainder theorem and Lemma \ref{lem:symmetric} give a symmetric polynomial $B$ with $B\equiv1\pmod{D_i}$ and $B\equiv-1\pmod{D_j}$. Neither sign of $B$ is a norm modulo $D$. Thus (3) is necessary.

Conversely, assume (1)--(3). By (1) and (2), the Alexander module of $K$ is $\bigoplus_i\Lambda/(D_i)\cong\Lambda/(D)$, hence is cyclic. For a symmetric $B$, condition (1) gives solutions $r_i\overline{r_i}\equiv\varepsilon_i B\pmod{D_i}$ with $\varepsilon_i=\pm1$. Whenever $s\overline{s}\equiv-1\pmod{D_i}$ is soluble, multiplying $r_i$ by $s$ reverses its sign. By (3), we can arrange that the sign is the same for all indices. The Chinese remainder theorem then gives $r$ with $r\equiv r_i\pmod{D_i}$ for all $i$, and consequently $r\overline{r}\equiv\pm B\pmod D$. Theorem \ref{thm:criterion} finishes the proof.
\end{proof}

\begin{corollary}
Every connected summand of a complete Alexander neighbor is a complete Alexander neighbor.
\end{corollary}

\begin{corollary}
If a prime knot occurs more than once in the prime decomposition of a complete Alexander neighbor, its Alexander polynomial is one. In particular, if all prime summands have nontrivial Alexander polynomial, they are pairwise distinct.
\end{corollary}
\begin{proof}
A polynomial comaximal with itself is a unit. Apply Theorem \ref{thm:sum} to the two copies of a repeated prime summand.
\end{proof}

\begin{theorem}\label{thm:fibered}
There is a sequence of pairwise distinct prime fibered knots $P_1,P_2,\ldots$, with $u(P_i)=1$ and $\Delta_{P_i}\ne1$, such that the connected sum of any nonempty finite collection of distinct members of the sequence is a complete Alexander neighbor.
\end{theorem}
\begin{proof}
Define recursively
\[
F_i=1+t(t^2-t^{-2})\prod_{j<i}D_j,\qquad D_i=F_i\overline{F_i},
\]
with the empty product equal to one. Each $D_i$ is symmetric and $D_i(1)=1$. If $\prod_{j<i}D_j$ has extreme exponents $\pm d$ and extreme coefficient $\pm1$, then $F_i$ has extreme exponents $d+3$ and $-d-1$, with coefficients of absolute value one. Thus $D_i$ is nontrivial and monic (its leading coefficient has absolute value one), by induction.

For a fixed $i$, put $g=(t-t^{-1})\prod_{j<i}D_j$ and $h=(t+t^{-1})g$. Then $\overline{h}=-h$, $F_i=1+th$, and $\overline{F_i}=1-t^{-1}h$. Since $h^2=g(F_i-\overline{F_i})$,
\[
1=(1-th)F_i+t^2h^2=(1-th+t^2g)F_i-t^2g\overline{F_i}.
\]
Hence $F_i,\overline{F_i}$ are comaximal. For $i<j$, the definition gives $F_j\equiv\overline{F_j}\equiv1\pmod{D_i}$, so $D_j\equiv1\pmod{D_i}$. The nonunit polynomials $D_i$ are therefore pairwise comaximal and distinct.

By Nakamura \cite[Theorem 1.2]{Nakamura}, each $D_i$ is realized by a fibered knot $P_i$ with unknotting number one. Each $P_i$ is prime by Scharlemann \cite{Scharlemann}. Proposition \ref{prop:crt} gives completeness, and its proof represents $-1$ as a norm modulo each $D_i$. Theorem \ref{thm:sum} now applies to every finite collection of distinct members of the sequence.
\end{proof}

\begin{corollary}
For every positive integer $n$, there is a fibered complete Alexander neighbor having exactly $n$ prime summands, each with nontrivial Alexander polynomial. Its algebraic unknotting number is one.
\end{corollary}
\begin{proof}
Take the connected sum of the first $n$ knots of Theorem \ref{thm:fibered}. Connected sums of fibered knots are fibered \cite{Lickorish}. The Alexander polynomial is nontrivial, and completeness gives a crossing change to a knot with Alexander polynomial one.
\end{proof}

\section{Examples and counterexamples}
\begin{proposition}\label{prop:parity}
For $a\in\Z$, the polynomial $D_a=1-a^2(t-t^{-1})^2$ is realized by a complete Alexander neighbor if and only if $a$ is even.
\end{proposition}
\begin{proof}
For even $a$, put $F=1+a(t-t^{-1})$. Then $D_a=F\overline{F}$ and
\[
F-\frac a2(t-t^{-1})(F+\overline{F})=1.
\]
Apply Proposition \ref{prop:crt} and the realization theorem of Kondo and Sakai. If $a$ is odd, let $\zeta=e^{2\pi i/3}$. The congruence $r\overline{r}\equiv\pm2\pmod{D_a}$ would give, since $D_a(\zeta)=1+3a^2\equiv0\pmod4$,
\[
r(\zeta)r(\zeta^{-1})\equiv2\pmod{4\Z[\zeta]}.
\]
Writing $r(\zeta)=x+y\zeta$ with $x,y\in\Z$ gives $x^2-xy+y^2\equiv2\pmod4$. Reducing modulo two forces both $x$ and $y$ to be even, a contradiction.
\end{proof}

\begin{theorem}\label{thm:positive}
Every knot with Alexander polynomial
\[
D=13-6(t^2+t^{-2})
\]
and cyclic Alexander module is a complete Alexander neighbor. However, $D$ admits no factorization $D=F\overline{F}$ with $F$ and $\overline{F}$ comaximal in $\Lambda$.
\end{theorem}
\begin{proof}
We have $D=(3t^2-2)(3t^{-2}-2)$. These are nonassociate irreducible factors, and both vanish at $t=2$ modulo five. Unique factorization therefore rules out any comaximal factorization of the required form.

Put $s=\sqrt6$ and $R=\Z[1/6,s]$. For $w\in R$, write $w_+$ and $w_-$ for the residues in $\mathbb F_5$ obtained by substituting $s=1$ and $s=-1$, respectively. Let $B\in\Lambda$ be symmetric. The numbers $s/2,s/3$ are reciprocal roots of $D$. Thus
\[
w=B(s/2)=B(s/3),\qquad w_+=w_-,
\]
where the residue equality follows from $s/2+s/3=5s/6$ and the expression of $B$ as a polynomial in $t+t^{-1}$.

We first find $u,v\in R$ satisfying
\begin{equation}\label{eq:uv}
uv=w,\qquad u_+=v_-,\qquad u_-=v_+.
\end{equation}
The element $e=2+s$ is a unit in $R$, since $e^{-1}=(s-2)/2$, and $e_+=3$, $e_-=1$. If the common residue of $w$ is $c\ne0$, choose $k\in\{0,1,2,3\}$ with $3^k=c$ in $\mathbb F_5$. Taking $u=e^k$ and $v=w/e^k$ gives \eqref{eq:uv}.

If $w\ne0$ has common residue zero, divide by $1-s$ as often as possible in $R$, writing $w=(1-s)^j w_0$. This process terminates, since each division divides the product with the algebraic conjugate by $-5$, while denominators in $R$ involve only two and three. The identity
\[
\frac{a+bs}{1-s}=-\frac{a+6b+(a+b)s}{5},\qquad a,b\in\Z[1/6],
\]
shows that divisibility by $1-s$ in $R$ is equivalent to vanishing of the positive residue. Consequently $(w_0)_+\ne0$ and $(w_0)_-=0$, the latter because $(1-s)_-=2$. Choose $k$ with $3^k=(w_0)_+/2^j$ in $\mathbb F_5$ and put $u=(1-s)^j e^k,\qquad v=w_0/e^k$. Then $uv=w$, $u_+=v_-=0$, and $u_-=v_+=2^j$. For $w=0$, take $u=v=0$. This proves \eqref{eq:uv} in every case.

Now set $a=3v-2u$ and $b=s(u-v)$. Equation \eqref{eq:uv} gives $a_+=a_-$ and $b_+=b_-$. Hence both $a,b$ belong to $\Z[1/6,5s]$. If $x=5s/6$, then $x^2-4=1/6$ and $6x=5s$, so this ring is exactly $\Z[x]$. Write $a=A(x)$ and $b=C(x)$ for $A,C\in\Z[X]$, and set
\[
r(t)=A(t+t^{-1})+tC(t+t^{-1}).
\]
A direct calculation gives $r(s/2)=a+(s/2)b=u$ and $r(s/3)=a+(s/3)b=v$. Therefore $r\overline{r}-B$ vanishes at $s/2,s/3$, and also at their algebraic conjugates. These are the four distinct roots of $D$. As $D$ is primitive, Gauss's lemma yields $r\overline{r}\equiv B\pmod D$ in $\Lambda$. Theorem \ref{thm:criterion} proves the assertion.
\end{proof}

\begin{theorem}\label{thm:negative}
The Alexander polynomial
\[
D=145-72(t^2+t^{-2})
\]
has no self-reciprocal irreducible factor in $\Q[t,t^{-1}]$ or in $\Fp[t,t^{-1}]$ for any prime $p$. Nevertheless, no knot with Alexander polynomial $D$ is a complete Alexander neighbor. In particular, the question in \cite[p.~5]{Liu} has a negative answer.
\end{theorem}
\begin{proof}
First, $D=(9t^2-8)(9t^{-2}-8)$, with $D(1)=D(-1)=1$. The two factors are irreducible and nonassociate over $\Q$. Over $\Fp$, a self-reciprocal irreducible factor would divide both of these reciprocal factors. Any nonzero common root $a$ would satisfy $9a^2=8=9a^{-2}$, implying $81=64$ and thus $p=17$. But in $\mathbb F_{17}[t]$, we have $9t^2-8=9(t-4)(t+4),\qquad 4^{-1}=-4$. Both reciprocal factors therefore split into the same two linear factors, which are interchanged by inversion. Neither linear factor is self-reciprocal. This excludes every prime.

Suppose a knot with polynomial $D$ is a complete Alexander neighbor. By Theorem \ref{thm:criterion}, there is $r\in\Lambda$ satisfying $r\overline{r} \equiv\pm3\pmod D$. Put $s=\sqrt2$ and $a=2s/3$, so $a^{-1}=3s/4$ and $D(a)=0$. We obtain
\begin{equation}\label{eq:three}
r(a)r(a^{-1})=\pm3.
\end{equation}
Both values lie in $\Z[1/6,s]$, and $3$ is a unit in this ring. Thus $u=r(a)$ is a unit. Writing $u'$ for its algebraic conjugate, we have $uu'=\pm2^i3^j$ for integers $i,j$, since $uu'$ is a unit of $\Z[1/6]$.

For integers $x,y$, the congruence $x^2-2y^2\equiv0\pmod3$ implies $3\mid x,y$. Repeatedly dividing both by three shows that the exponent of three in any nonzero number $x^2-2y^2$ is even. Clearing denominators by a power of six therefore gives $j$ even. Since $-1$ and $2$ are squares modulo $17$, the nonzero residue of $uu'$ modulo $17$ must be a square.

On the other hand, reduce $\Z[1/6,s]$ modulo $17$ by substituting $s=6$ (as $6^2\equiv2\pmod{17}$). Then $a\equiv4$ and $a^{-1}\equiv-4$. The algebraic conjugate of $a$ is $-a$, so
\[
uu'=r(a)r(-a)\equiv r(a)r(a^{-1})=\pm3\pmod{17}.
\]
Neither $3$ nor $-3$ is a square modulo $17$, a contradiction. This proves nonexistence. Since $D$ is realized by a knot of unknotting number one \cite{Kondo,Sakai}, it provides the claimed counterexample within that class of knots as well.
\end{proof}

For a knot of unknotting number one with polynomial $D$ in Theorem \ref{thm:negative}, the target $B=3-2D=144(t^2+t^{-2})-287$ cannot occur at distance one: for such a knot the one-by-one surgery presentation gives the necessary congruence $r\overline{r}\equiv\pm B\equiv\pm3\pmod D$. Thus the obstruction gives an explicit missing Alexander polynomial.

Theorems \ref{thm:positive} and \ref{thm:negative} show that the conditions of \cite[Proposition 2 and Theorem 5]{Liu} are respectively stronger and weaker than completeness for knots of unknotting number one. Both examples have determinant one and no self-reciprocal irreducible factor over $\Q$ or any finite prime field (for the first example, use Proposition \ref{prop:finite}). Thus the factorization conditions alone do not determine completeness.

\noindent\textbf{AI disclosure.}
OpenAI's ChatGPT Sol 6.2 was used to assist with exposition and the refinement of mathematical arguments. The author takes full responsibility for the final content.

\bibliographystyle{plain}
\bibliography{references}

\end{document}